\documentclass[11pt]{article}

\usepackage[margin=1in]{geometry}
\usepackage{amsmath,amssymb,amsthm}
\RequirePackage[colorlinks,citecolor=blue,urlcolor=blue]{hyperref}
\usepackage{booktabs}
\usepackage{array}
\usepackage{microtype}
\usepackage{pgfplots}
\pgfplotsset{compat=1.18}

\title{Supremum distribution of series of weighted $\varphi$-sub-Gaussian processes with a continuous deviation}
\author{Dmytro Tykhonenko, Rostyslav Yamnenko \\ \small Taras Shevchenko National University of Kyiv, Ukraine}
\date{27.12.2026}

\theoremstyle{dgthm}
\newtheorem{theorem}{Theorem}[section]
\newtheorem{lemma}[theorem]{Lemma}
\newtheorem{corollary}[theorem]{Corollary}
\theoremstyle{dgdef}
\newtheorem{definition}[theorem]{Definition}
\newtheorem{remark}[theorem]{Remark}
\numberwithin{equation}{section}
\newcommand{\R}{\mathbb{R}}
\newcommand{\E}{\mathbb{E}}
\newcommand{\dP}{\mathbf{P}}
\newcommand{\T}{\mathbf{T}}

\begin{document}
\maketitle

\begin{abstract}
We study infinite weighted sums $\sum_{i=1}^{\infty}w_i(t)X_i(t)$ of independent $\varphi_i$-sub-Gaussian random processes with a continuous deviation $f(t)$. Sums of Orlicz N-functions with a common argument, which arise when estimates for finite sums are applied directly, diverge for series. We therefore introduce a condition controlling the whole sequence of summands by one function $\Phi$ and prove the convergence of such series. Using the entropy method, we obtain estimates for the distribution of the supremum of a series with a deviation and of the supremum of its increments over sets $\{\rho(t,s)<\varepsilon\}$. These results generalize earlier estimates for finite weighted sums. As an application, explicit bounds are derived for series of weighted fractional Brownian motions with a linear drift and a finite set of Hurst indices; in the Gaussian case the bound is optimized in closed form.
\end{abstract}

\section{Introduction}

Many questions about random processes reduce to the behaviour of their trajectories: whether they are continuous, how fast they may grow, and how large their supremum can be. For Gaussian processes these questions are well understood, but a number of models lead to processes whose tails are lighter or heavier than Gaussian ones. A convenient framework for such processes is given by the spaces $Sub_{\varphi}(\Omega)$ of $\varphi$-sub-Gaussian random variables, in which the Gaussian moment generating function is replaced by an exponent of an Orlicz N-function $\varphi$ \cite{BuldyginKoz2000, GiulianoKozNik03, KozOstr1986, KozVas2000}.

Bounds for the supremum of $\varphi$-sub-Gaussian processes are usually derived by the entropy method going back to Dudley \cite{Dudley1967}. One covers the parameter set by small balls, controls the process on the centres by the exponential moment inequality of the space $Sub_{\varphi}(\Omega)$, and connects the levels of the covering by a chaining argument; the number of balls enters the final estimate through an entropy integral \cite{BuldyginKoz2000, KozVas2000, VasKozYam2005}. In applications to risk and queueing theory one needs the probability that a process crosses a level that changes in time, for example a linear one. This leads to processes with a continuous deviation $f(t)$. For finite weighted sums $\sum_{i=1}^{n}w_i(t)X_i(t)-f(t)$ of independent processes the distribution of the supremum was estimated in \cite{Tykhonenko2023}, and the distribution of the supremum of their increments over the sets $\{\rho(t,s)<\varepsilon\}$ in \cite{Tykhonenko2026}.

In the present paper the number of summands is infinite, that is, we study the series $\sum_{i=1}^{\infty}w_i(t)X_i(t)$, where $X_i$ are independent $\varphi_i$-sub-Gaussian processes. Such a passage is not automatic. In the estimates for finite sums every summand $\varphi_i$ is evaluated at the same argument, and for infinitely many summands the resulting series $\sum_{i}\varphi_i(\lambda\sigma)$ is, as a rule, divergent. We therefore keep an individual bound $\sigma_i$ for each summand and require that the whole sequence $\sum_i\varphi_i(\lambda\sigma_i(h))$ be dominated by a single function $\Phi(\lambda\sigma(h))$. Under this assumption we show that the series converges, estimate the distribution of its supremum in the presence of a deviation, and estimate the supremum of its increments over the sets $\{\rho(t,s)<\varepsilon\}$. The general results are applied to series of weighted fractional Brownian motions \cite{KozSotVas2001} with a linear drift whose Hurst indices take finitely many values.

Section~\ref{sec:prelim} recalls the facts on $\varphi$-sub-Gaussian random variables that we need and states the conditions imposed on the summands. Section~\ref{sec:series} contains two lemmas on series of independent $\varphi_i$-sub-Gaussian random variables and the bound for the supremum of the series with a deviation. The increments are treated in Section~\ref{sec:incr}, and fractional Brownian motions in Section~\ref{sec:fbm}. A short summary is given in Section~\ref{sec:concl}.

\section{Preliminaries}
\label{sec:prelim}

Throughout the paper $\{\Omega,\mathcal{F},\dP\}$ is a standard probability space.

\begin{definition}[\cite{BuldyginKoz2000, KozOstr1986}]
An Orlicz N-function is a continuous, even and convex function $\varphi\colon\R\to[0,\infty)$ such that $\varphi(x)=0$ only for $x=0$ and
\begin{equation*}
\frac{\varphi(x)}{x}\to0 \quad\text{as}\quad x\to0, \qquad \frac{\varphi(x)}{x}\to\infty \quad\text{as}\quad x\to\infty.
\end{equation*}
\end{definition}

We shall assume that the N-functions under consideration satisfy \textbf{Condition $Q$}: $\liminf_{x\to0}\varphi(x)/x^2=c$ for some $c\in(0,\infty]$.

\begin{definition}[\cite{GiulianoKozNik03, KozOstr1986}]
Let an N-function $\varphi$ satisfy Condition $Q$. A centred random variable $\xi$ belongs to the space $Sub_{\varphi}(\Omega)$ of $\varphi$-sub-Gaussian random variables if its moment generating function is finite on $\R$ and, for some $a>0$,
$$
\E\exp\{\lambda\xi\} \le \exp\{\varphi(\lambda a)\}, \qquad \lambda\in\R.
$$
A process $\xi=\{\xi(t), t \in \T\}$ is $\varphi$-sub-Gaussian if $\xi(t)\in Sub_{\varphi}(\Omega)$ for every $t\in\T$.
\end{definition}

\begin{theorem}[\cite{BuldyginKoz2000, GiulianoKozNik03}]
\label{tau_ksi}
The functional
$$
\tau_{\varphi}(\xi) = \inf\{a\ge 0\colon \E\exp\{\lambda\xi\} \le \exp\{\varphi(a\lambda)\}, \lambda \in \R\}
$$
is a norm, and $Sub_{\varphi}(\Omega)$ is a Banach space with respect to it. For every $\xi\in Sub_{\varphi}(\Omega)$ and $\lambda\in\R$
\begin{equation}
\E\exp(\lambda\xi) \le \exp(\varphi(\lambda\tau_\varphi(\xi))),
\end{equation}
and for every $r>0$ there is a constant $c_r>0$, independent of $\xi$, with
\begin{equation}
\left(\E|\xi|^r\right)^{1/r} \le c_r\tau_\varphi(\xi).
\end{equation}
\end{theorem}

We shall also use processes that are $\varphi$-sub-Gaussian in a stronger sense.

\begin{definition}[\cite{KozKovalchuk1998}]
\label{ssub_gaussian}
A family $\Delta\subset Sub_{\varphi}(\Omega)$ is strictly $\varphi$-sub-Gaussian if there is a constant $C_{\Delta}$, called the determining constant of $\Delta$, such that for every countable collection $\xi_i\in\Delta$, $i \in I$, and all real $\lambda_i$
\begin{equation*}
\tau_{\varphi}\left(\sum_{i \in I} \lambda_i \xi_i\right) \le C_{\Delta} \left(\E\left(\sum_{i \in I} \lambda_i \xi_i\right)^2\right)^{1/2}.
\end{equation*}
A process $\xi=\{\xi(t), t \in \T\}$ is strictly $\varphi$-sub-Gaussian with determining constant $C_\xi$ if the family $\{\xi(t), t \in \T\}$ has this property.
\end{definition}

By \cite{KozKovalchuk1998}, the closure of the linear span of a strictly $\varphi$-sub-Gaussian family in $L_2(\Omega)$ is again strictly $\varphi$-sub-Gaussian, and its determining constant does not change.

The parameter set $\T$ is endowed with a pseudometric $\rho$. For $u>0$ we write $N_\T(u)$ for the smallest number of closed $\rho$-balls of radius $u$ that cover $\T$, and $H_\T(u)=\ln N_\T(u)$ for the metric entropy; if no finite covering exists, $N_\T(u)=H_\T(u)=\infty$. The inverse of a monotone function $g$ is denoted by $g^{(-1)}$.

The deviation $f$ is assumed to satisfy

\textbf{Condition $F$.} The function $f=\{f(t), t \in \T\}$ is continuous and
\[|f(u)-f(v)| \le \delta(\rho(u,v)),\qquad u,v\in\T,\]
for some nonnegative monotonically increasing function $\delta=\{\delta(s), s>0\}$.

The summands are $Z_i(t)=w_i(t)X_i(t)$, where $X_i = \{X_i(t), t \in \T\}$, $i\ge1$, are independent separable processes with $X_i(t)\in Sub_{\varphi_i}(\Omega)$ and $w_i=\{w_i(t), t \in \T\}$ are continuous functions. The following condition replaces, for infinite sums, the conditions on the increments used for finite sums in \cite{Tykhonenko2023}.

\textbf{Condition $W\Sigma$.} There exist continuous monotonically increasing functions $\sigma_i(h)$, $h\ge0$, $i\ge1$, tending to $0$ as $h\to0$, such that
\begin{equation}
\label{eq:sigma_i}
\sup_{\rho(t,s)\le h} \tau_{\varphi_i}\big(w_i(t)X_i(t) - w_i(s)X_i(s)\big) \le \sigma_i(h);
\end{equation}
there exist a continuous even function $\Phi$, increasing on $[0,\infty)$ with $\Phi(0)=0$, and a continuous increasing function $\sigma(h)$, $h\ge0$, with $\sigma(h)\to0$ as $h\to0$, such that
\begin{equation}
\label{eq:Phi_cond}
\sum_{i=1}^{\infty}\varphi_i\big(\lambda\sigma_i(h)\big)\le\Phi\big(\lambda\sigma(h)\big),\qquad \lambda>0,\ h\ge0;
\end{equation}
and, with $\gamma_i(u)=\tau_{\varphi_i}(X_i(u))$,
\begin{equation}
\label{eq:Gamma_cond}
\Gamma(\lambda,u)=\sum_{i=1}^{\infty}\varphi_i\big(\lambda |w_i(u)|\gamma_i(u)\big)<\infty,\qquad \lambda>0,\ u\in\T.
\end{equation}

\begin{remark}
\label{rem:Phi}
If $\sigma$ were simply a common bound for all $\sigma_i$, the left-hand side of \eqref{eq:Phi_cond} would contain infinitely many terms with the same argument and would diverge already for identical $\varphi_i$. Let us indicate how $\Phi$ and $\sigma$ can be chosen.

1) Suppose that $\varphi_i\le\varphi$ for all $i$, where $\varphi$ is an N-function and $x\mapsto\varphi(\sqrt{x})$ is convex on $[0,\infty)$; the Gaussian function $\varphi(x)=x^2/2$ is an example. A convex function that vanishes at zero is superadditive on $[0,\infty)$, hence
\[
\sum_{i=1}^{\infty}\varphi_i(\lambda\sigma_i(h))\le\sum_{i=1}^{\infty}\varphi\left(\sqrt{\lambda^2\sigma_i^2(h)}\right)\le\varphi\left(\lambda\Big(\sum_{i=1}^{\infty}\sigma_i^2(h)\Big)^{1/2}\right).
\]
Thus one may take $\Phi=\varphi$ and $\sigma(h)=\left(\sum_{i=1}^{\infty}\sigma_i^2(h)\right)^{1/2}$ whenever this series converges and tends to zero as $h\to0$.

2) For $\varphi_i(x)=|x|^m/m$ with $1<m\le 2$ and all $i$ one may take $\Phi(x)=|x|^m/m$ and $\sigma(h)=\left(\sum_{i=1}^{\infty}\sigma_i^m(h)\right)^{1/m}$.

3) If only $n$ summands are present, \eqref{eq:Phi_cond} holds with $\Phi=\sum_{i=1}^{n}\varphi_i$ and $\sigma(h)=\max_{1\le i\le n}\sigma_i(h)$.
\end{remark}

To measure the size of $\T$ we use, as in \cite{Tykhonenko2023}, an entropy integral with a weight function $r$. Let $r = \{r(u), u \ge 1\}$ be continuous and increasing, $r(u) > 0$ for $u > 1$, and let $t\mapsto r(\exp\{t\})$ be convex on $[0,\infty)$. For $0<\beta\le\sigma\big(\inf_{s \in \T} \sup_{t \in \T} \rho(t,s)\big)$ and $p\in(0,1)$ put
\begin{equation}
\label{eq:entropy_integral}
I_\sigma(\beta, p) = \frac{1}{\beta p} \int_0^{\beta p} r\big(N_\T(\sigma^{(-1)}(u))\big)\, du ,
\end{equation}
where $\sigma$ is the function from \eqref{eq:Phi_cond}.

\textbf{Condition $RW\Sigma$.} Condition $W\Sigma$ holds and $I_\sigma(\beta,p)<\infty$ for all $p\in(0,1)$.

\section{Supremum of a series of weighted processes}
\label{sec:series}

The next two lemmas allow us to pass from finite sums to series.

\begin{lemma}
\label{lem:series}
Let $\xi_i\in Sub_{\varphi_i}(\Omega)$, $i\ge1$, be independent random variables and for all $\lambda>0$
\[
S(\lambda)=\sum_{i=1}^{\infty}\varphi_i(\lambda\tau_{\varphi_i}(\xi_i))<\infty.
\] Then the series $\xi=\sum_{i=1}^{\infty}\xi_i$ converges almost surely and in $L_2(\Omega)$, and for all $\lambda>0$
\begin{equation}
\label{eq:series_moments}
\E\xi^2\le\frac{2}{\lambda^2}S(\lambda)e^{S(\lambda)},\qquad \E\exp\{\pm\lambda\xi\}\le\exp\{S(\lambda)\}.
\end{equation}
\end{lemma}

\begin{proof}
Let $\tau_i=\tau_{\varphi_i}(\xi_i)$. From the inequality $x^2\le e^x+e^{-x}-2$ and Theorem~\ref{tau_ksi}
\[
\lambda^2\E\xi_i^2\le\E e^{\lambda\xi_i}+\E e^{-\lambda\xi_i}-2\le2\left(e^{\varphi_i(\lambda\tau_i)}-1\right)\le2\varphi_i(\lambda\tau_i)e^{S(\lambda)},
\]
since $e^x-1\le xe^x$, $x\ge0$, and $\varphi_i(\lambda\tau_i)\le S(\lambda)$. Therefore $\sum_{i=1}^{\infty}\E\xi_i^2<\infty$. Since $\xi_i$ are independent and centered, the series converges in $L_2(\Omega)$ and almost surely, $\E\xi^2=\sum_{i=1}^{\infty}\E\xi_i^2$, and the first inequality in \eqref{eq:series_moments} follows. For the partial sums, by independence, $\E\exp\{\pm\lambda\sum_{i=1}^{N}\xi_i\}\le\exp\{\sum_{i=1}^{N}\varphi_i(\lambda\tau_i)\}\le e^{S(\lambda)}$, and the second inequality follows from Fatou's lemma.
\end{proof}

\begin{lemma}
\label{lem:triangle}
Let \eqref{eq:Phi_cond} hold, let $h_j\ge0$ and $c_j\ge0$, $j\ge1$, be a finite or countable set of numbers such that $A=\sum_jc_j\sigma(h_j)\in(0,\infty)$, and let $0\le a_i\le\sum_jc_j\sigma_i(h_j)$ for all $i\ge1$. Then for all $\lambda>0$
\[
\sum_{i=1}^{\infty}\varphi_i(\lambda a_i)\le\Phi(\lambda A).
\]
\end{lemma}

\begin{proof}
We can keep only the indices $j$ with $c_j>0$ and $h_j>0$; for them $\sigma(h_j)>0$, because $\sigma$ is increasing. Put $\theta_j=c_j\sigma(h_j)/A$, then $\sum_j\theta_j=1$. Since $\varphi_i$ is increasing on $[0,\infty)$ and convex,
\[
\varphi_i(\lambda a_i)\le\varphi_i\left(\sum_j\theta_j\frac{\lambda A}{\sigma(h_j)}\sigma_i(h_j)\right)\le\sum_j\theta_j\varphi_i\left(\frac{\lambda A}{\sigma(h_j)}\sigma_i(h_j)\right).
\]
The sums $\sum_jc_j\sigma_i(h_j)$ are finite, since \eqref{eq:Phi_cond} with $\lambda=1/\sigma(h)$ gives $\sigma_i(h)\le\varphi_i^{(-1)}(\Phi(1))\,\sigma(h)$. It remains to sum over $i$ and to apply \eqref{eq:Phi_cond} with $\lambda A/\sigma(h_j)$ instead of $\lambda$ for each $j$.
\end{proof}

A similar argument, in which H\"older's inequality is applied with weights proportional to the contributions of the terms of a series, was used in \cite{KozVas2000} to estimate the supremum of a process over a countable union of compact sets.

Throughout the rest of the paper, $X(t)=\sum_{i=1}^{\infty}w_i(t)X_i(t)$, $t\in\T$. If Condition $W\Sigma$ holds, then by \eqref{eq:Gamma_cond} and Lemma~\ref{lem:series} this series converges almost surely for every $t\in\T$. Moreover, applying Lemma~\ref{lem:series} to $\xi_i=w_i(t)X_i(t)-w_i(s)X_i(s)$, we obtain from \eqref{eq:sigma_i} and \eqref{eq:Phi_cond} that for all $\lambda>0$
\begin{equation}
\label{eq:incr_exp}
\E\exp\{\lambda(X(t)-X(s))\}\le\exp\{\Phi(\lambda\sigma(\rho(t,s)))\},
\end{equation}
\begin{equation}
\label{cont_in_proba}
\dP\{|X(t)-X(s)|>\varepsilon\}\le\frac{\E(X(t)-X(s))^2}{\varepsilon^2}\le\frac{2}{\varepsilon^2}\Phi(\sigma(\rho(t,s)))e^{\Phi(\sigma(\rho(t,s)))}\to0,
\end{equation}
when $\rho(t,s)\to0$. Thus the process $X$ is continuous in mean square and in probability, and we consider its separable modification. The next theorem generalizes Theorem~3.1 of \cite{Tykhonenko2023}, where the distribution of the supremum was estimated for a finite weighted sum $\sum_{i=1}^{n}w_i(t)X_i(t)$ with a continuous deviation, to the case of infinite sums.

\begin{theorem}
\label{thm_3}
Let $X_i=\{X_i(t), t \in \T\}$ be $\varphi_i$-sub-Gaussian processes, weighted by continuous functions $\{w_i(t), t \in \T\}$, $i = \overline{1,\infty}$, which satisfy Condition $RW\Sigma$, and let a continuous function $f=\{f(t), t \in \T\}$ satisfy Condition $F$. Let
\[L(\beta, p) = \sum_{k=2}^{\infty}\delta\left(\sigma^{(-1)}(\beta p^{k-1})\right) < \infty.\]
Then for all $p \in (0,1)$, $\lambda>0$ and $x>0$
\begin{equation}
\label{eq:exp_sup}
\begin{gathered}
\E\exp\left\{\lambda \sup_{t \in \T} \left(X(t) - f(t)\right)\right\} \le Q^{+}(\lambda), \\
\E\exp\left\{\lambda \sup_{t \in \T} \left|X(t) - f(t)\right|\right\} \le Q^{+}(\lambda)+Q^{-}(\lambda),
\end{gathered}
\end{equation}
\begin{equation}
\label{eq:prob_sup}
\begin{aligned}
&\dP\left\{\sup_{t \in \T} \left(X(t) - f(t)\right) > x\right\} \le \inf_{\lambda>0}e^{-\lambda x}Q^{+}(\lambda),\\
&\dP\left\{\inf_{t \in \T} \left(X(t) - f(t)\right) < -x\right\} \le \inf_{\lambda>0}e^{-\lambda x}Q^{-}(\lambda),\\
&\dP\left\{\sup_{t \in \T} \left|X(t) - f(t)\right| > x\right\} \le \inf_{\lambda>0}e^{-\lambda x}Q^{+}(\lambda)+\inf_{\lambda>0}e^{-\lambda x}Q^{-}(\lambda),
\end{aligned}
\end{equation}
where
\begin{equation}
\begin{aligned}
Q^{\pm}(\lambda) &= \exp\left\{\sup_{u \in \T}\left((1-p)\,\Gamma\left(\frac{\lambda}{1-p},u\right)\mp\lambda f(u)\right)+p\,\Phi\left(\frac{\lambda\beta}{1-p}\right)\right. + \\
& + \left. \lambda L(\beta, p)\right\} \times r^{(-1)}\left(I_\sigma(\beta, p)\right).
\label{eq:Q_def}
\end{aligned}
\end{equation}
\end{theorem}

\begin{proof}
The scheme of the proof follows the proof of Theorem~3.1 in \cite{Tykhonenko2023}; the main changes are caused by the passage to infinite sums. Denote $Y(t)=X(t)-f(t)$ and $\varepsilon_k=\sigma^{(-1)}(\beta p^k)$, $k\ge1$. Let $V_{\varepsilon_k}$ denote a set of the centers of closed balls with radii $\varepsilon_k$, which forms a minimal covering of the space $(\T,\rho)$. The number of elements in the set $V_{\varepsilon_k}$ is equal to $N_\T(\varepsilon_k)$. By \eqref{cont_in_proba} and continuity of $f$ the process $Y$ is continuous in probability. Hence the countable set $V=\bigcup_{k=1}^\infty V_{\varepsilon_k}$ is a set of separability of the process $Y$ and with probability one
\begin{equation}
\label{sup_eq}
\sup_{t\in \T} Y(t) = \sup_{t\in V} Y(t).
\end{equation}

Consider mappings $\alpha_m\colon V\to V_{\varepsilon_m}$, $m\ge1$, where $\alpha_m(t)=t$ if $t\in V_{\varepsilon_m}$, and otherwise $\alpha_m(t)$ is a point of $V_{\varepsilon_m}$ such that $\rho(t,\alpha_m(t))\le\varepsilon_m$. If there exist several such points, we choose one of them. The family of mappings $\{\alpha_m, m\ge1\}$ is called the $\alpha$-procedure for choosing points in $V$ (see \cite{BuldyginKoz2000}, p. 94).

By \eqref{cont_in_proba}, $\E(X(t)-X(\alpha_m(t)))^2\le2\Phi(\beta p^m)e^{\Phi(\beta p^m)}\to0$ as $m\to\infty$ for every $t\in V$. Since the set $V$ is countable, by the diagonal procedure there exists a common subsequence $m_j\to\infty$ such that with probability one $Y(t)-Y(\alpha_{m_j}(t))\to 0$ as $j\to\infty$ for all $t\in V$ simultaneously.

Let $t$ be an arbitrary point of the set $V$. Denote $t_m=\alpha_m(t)$, $t_{m-1}=\alpha_{m-1}(t_m), \ldots, t_1=\alpha_1(t_2)$. Since
\[
Y(t)=Y(t_1)+\sum_{k=2}^{m}(Y(t_k)-Y(t_{k-1}))+Y(t)-Y(\alpha_m(t)),
\]
we have with probability one
\begin{equation}
\label{sup_ineq_lim}
\sup_{t\in \T}Y(t)\le \liminf_{j\rightarrow\infty}\left(\max_{u\in V_{\varepsilon_1}}Y(u)+\sum_{k=2}^{m_j}\max_{u\in V_{\varepsilon_k}}(Y(u)-Y(\alpha_{k-1}(u)))\right).
\end{equation}

Take numbers $\{q_k, k \ge 1\}$ such that $q_k>1$ and $\sum_{k=1}^{\infty}q_k^{-1} = 1$. By Fatou's lemma, H\"older's inequality and \eqref{sup_ineq_lim} we have that for all $\lambda>0$
\begin{equation}
\begin{aligned}
\label{exp_ineq}
\E\exp\Big\{\lambda \sup_{t\in \T}Y(t)\Big\} & \le \liminf_{j\to\infty}\Big(\E\exp\Big\{q_1\lambda \max_{u\in V_{\varepsilon_1}}Y(u)\Big\}\Big)^{\frac{1}{q_1}} \times \\
& \times \prod_{k=2}^{m_j}\Big(\E\exp\Big\{q_k\lambda \max_{u\in V_{\varepsilon_k}}(Y(u)-Y(\alpha_{k-1}(u)))\Big\}\Big)^{\frac{1}{q_k}}.
\end{aligned}
\end{equation}

By Lemma~\ref{lem:series}, $\E\exp\{q_1\lambda X(u)\}\le\exp\{\Gamma(q_1\lambda,u)\}$, hence
\begin{equation}
\label{exp_ineq_u}
\begin{aligned}
& \Big(\E\exp\Big\{q_1\lambda\max_{u \in V_{\varepsilon_1}}Y(u)\Big\}\Big)^{1/q_1} \le \Big(\sum_{u \in V_{\varepsilon_1}} \exp \{\Gamma(q_1\lambda,u)-q_1 \lambda f(u)\} \Big)^{1/q_1} \\
& \le \left(N_\T(\varepsilon_1)\right)^{1/q_1} \exp\left\{\sup_{u \in \T}\left(\frac{1}{q_1}\Gamma(q_1\lambda,u) - \lambda f(u)\right)\right\}.
\end{aligned}
\end{equation}

For $u\in V_{\varepsilon_k}$ we have $\rho(u,\alpha_{k-1}(u))\le\varepsilon_{k-1}$ and $\sigma(\varepsilon_{k-1})=\beta p^{k-1}$. Therefore from \eqref{eq:incr_exp} and Condition $F$
\begin{equation}
\label{exp_ineq_diff}
\begin{aligned}
& \Big(\E\exp\Big\{q_k\lambda \max_{u\in V_{\varepsilon_k}}(Y(u)-Y(\alpha_{k-1}(u)))\Big\}\Big)^{1/q_k} \le \\
& \le (N_\T(\varepsilon_k))^{1/q_k}\exp\left\{\frac{1}{q_k}\Phi(q_k\lambda\beta p^{k-1})+\lambda\delta(\sigma^{(-1)}(\beta p^{k-1}))\right\}.
\end{aligned}
\end{equation}

The right-hand sides of \eqref{exp_ineq_diff} are not less than one, so the finite product in \eqref{exp_ineq} can be replaced by the infinite one. After substitution of $q_k = p^{1-k}/(1-p)$, $k \ge 1$, for which $\sum_{k=2}^{\infty}q_k^{-1}=p$ and $q_k\beta p^{k-1}=\beta/(1-p)$, we have
\begin{equation}
\label{eq:before_r}
\begin{aligned}
& \E\exp\Big\{\lambda \sup_{t\in \T}Y(t)\Big\} \le \exp\left\{p\,\Phi\left(\frac{\lambda\beta}{1-p}\right)+\lambda L(\beta,p)\right\} \times \\
& \times \exp\left\{\sup_{u \in \T}\left((1-p)\Gamma\left(\frac{\lambda}{1-p},u\right) - \lambda f(u)\right)\right\} \times \\
& \times \exp\left\{\sum_{k=1}^{\infty}(1-p)p^{k-1}H_\T(\sigma^{(-1)}(\beta p^k))\right\}.
\end{aligned}
\end{equation}

In the same way as in \cite[Theorem 3.5]{VasKozYam2005} we obtain
\begin{equation}
\label{eq:r_inv}
\exp\left\{\sum_{k=1}^{\infty}(1-p)p^{k-1}H_\T(\sigma^{(-1)}(\beta p^k))\right\} \le r^{(-1)}(I_{\sigma}(\beta,p)).
\end{equation}

Inequalities \eqref{eq:before_r} and \eqref{eq:r_inv} give the first estimate in \eqref{eq:exp_sup}. The processes $-X_i$ and the function $-f$ satisfy the same conditions with the same $\sigma_i$, $\sigma$, $\Phi$, $\Gamma$ and $\delta$, hence $\E\exp\{\lambda\sup_{t\in\T}(-Y(t))\}\le Q^{-}(\lambda)$. Since $\exp\{\lambda\sup_{t\in\T}|Y(t)|\}\le\exp\{\lambda\sup_{t\in\T}Y(t)\}+\exp\{\lambda\sup_{t\in\T}(-Y(t))\}$, we obtain the second estimate in \eqref{eq:exp_sup}. The estimates \eqref{eq:prob_sup} follow from Chebyshev's inequality.
\end{proof}

\section{Supremum of increments}
\label{sec:incr}

The next two theorems extend Theorems~1 and~2 of \cite{Tykhonenko2026}, obtained there for finite weighted sums, to infinite sums. In these theorems we evaluate the increments of the process $X$ in terms of the entropy integral $I_\sigma$ given by \eqref{eq:entropy_integral}. Let $\beta = \sigma\left(\inf_{u \in \T} \sup_{v \in \T} \rho(v, u)\right)$ and $\varepsilon_m = \sigma^{(-1)}(\beta p^m)$, $m = \overline{1, \infty}$, where $\sigma$ is the function from \eqref{eq:Phi_cond}.

\begin{theorem}
\label{exp_sup_diff}
Let $X_i = \{X_i(t), t \in \T\}$ be $\varphi_i$-sub-Gaussian processes, weighted by continuous functions $\{w_i(t), t \in \T\}$, $i = \overline{1,\infty}$. Let Condition $RW\Sigma$ hold and a continuous function $f = \{f(t), t \in \T\}$ satisfy Condition $F$. Then for any $p \in (0, 1)$, $\lambda > 0$ and any $\varepsilon > 0$ such that $\sigma(\varepsilon)<\beta$
\begin{equation}
\label{eq:incr_main}
\begin{aligned}
\E &\exp\left\{\lambda \sup_{t,s \in \T \colon \rho(t,s)<\varepsilon} \left|\sum_{i=1}^{\infty}\left[w_i(t)X_i(t) - w_i(s)X_i(s)\right] - \left[f(t)-f(s)\right]\right|\right\} \\
&\leq 2^p \exp\left\{\lambda\delta(\varepsilon)+(1-p)\,\Phi\left( \frac{\lambda\sigma(\varepsilon)(3 - p)}{(1 - p)^2} \right) + p\,\Phi\left( \frac{2\lambda\sigma(\varepsilon)}{p(1 - p)} \right) \right\} \times \\
& \times \Big(r^{(-1)}\big( I_\sigma(\beta p^{\kappa-1},p) \big)\Big)^{2-p},
\end{aligned}
\end{equation}
where $\kappa\ge1$ is such a number that $\beta p^\kappa\le\sigma(\varepsilon)<\beta p^{\kappa-1}$, and
\[
I_\sigma(\beta p^{\kappa-1},p)=\frac{1}{\beta p^\kappa} \int_0^{\beta p^\kappa} r\big( N_\T(\sigma^{(-1)}(u)) \big) du.
\]
\end{theorem}

\begin{proof}
The scheme of the proof follows the proof of Theorem~1 in \cite{Tykhonenko2026}; for square-Gaussian processes a similar argument was used in \cite{KozRozora2020}. The main differences are that another entropy integral is used and that all estimates of norms are made for the whole sequence of summands by means of Lemma~\ref{lem:triangle}.

\textit{Step 1.} If $\rho(t,s)<\varepsilon$, then by Condition $F$ and monotonicity of $\delta$
\[
\big|X(t)-X(s)-[f(t)-f(s)]\big|\le|X(t)-X(s)|+\delta(\varepsilon).
\]
Hence the left-hand side of \eqref{eq:incr_main} does not exceed $e^{\lambda\delta(\varepsilon)}I$, where
\[
I := \E \exp\Big\{ \lambda \sup_{\rho(t,s)<\varepsilon} |X(t) - X(s)| \Big\}.
\]

\textit{Step 2.} Let $V_{\varepsilon_m}$ be the set of centers of closed balls of radius $\varepsilon_m$ that form a minimal covering of $\T$; it contains $N_\T(\varepsilon_m)$ points. Denote $V_\kappa = \bigcup_{j=\kappa}^\infty V_{\varepsilon_j}$ and let $\alpha_m \colon V_\kappa \to V_{\varepsilon_m}$, $m \geq \kappa$, be the $\alpha$-procedure described in the proof of Theorem~\ref{thm_3}. As was shown there, $V_\kappa$ is a set of separability of the process $X$, so the supremum in $I$ can be taken over $t,s\in V_\kappa$, and there is a common subsequence $m_j\to\infty$ such that with probability one $X(t)-X(\alpha_{m_j}(t))\to0$ for all $t\in V_\kappa$.

Let $t,s\in V_\kappa$, $\rho(t,s)<\varepsilon$, $m>\kappa$. Denote $t_m=\alpha_m(t)$, $t_{l-1}=\alpha_{l-1}(t_l)$, $l=\overline{\kappa+1,m}$, and define $s_m,\ldots,s_\kappa$ in the same way. Put
\[
\zeta_l=\max_{u\in V_{\varepsilon_l}}|X(u)-X(\alpha_{l-1}(u))|,\quad l\ge\kappa+1.
\]
Then
\begin{equation}
\label{eq:chain_incr}
\begin{aligned}
|X(t)-X(s)|&\le|X(t)-X(t_m)|+|X(s)-X(s_m)|+\\
&+2\sum_{l=\kappa+1}^{m}\zeta_l+|X(t_\kappa)-X(s_\kappa)|.
\end{aligned}
\end{equation}

Let us estimate the norms of the summands of $X(t_\kappa)-X(s_\kappa)$. Denote
\[
\tau_i(u,v)=\tau_{\varphi_i}(w_i(u)X_i(u)-w_i(v)X_i(v)).
\]
Since $\rho(t_l,t_{l-1})\le\varepsilon_{l-1}$ and $\rho(t,t_m)\le\varepsilon_m$, the triangle inequality for the norm $\tau_{\varphi_i}$ yields for all $i\ge1$
\begin{equation}
\label{eq:pair_set}
\tau_i(t_\kappa,s_\kappa)\le\sigma_i(\varepsilon)+2\sum_{l=\kappa}^{\infty}\sigma_i(\varepsilon_l).
\end{equation}
Let $P$ be the set of all pairs $(u,v)$, $u,v\in V_{\varepsilon_\kappa}$, such that $\tau_i(u,v)\le\sigma_i(\varepsilon)+2\sum_{l=\kappa}^{\infty}\sigma_i(\varepsilon_l)$ for all $i\ge1$. Since
\[
\sigma(\varepsilon)+2\sum_{l=\kappa}^{\infty}\sigma(\varepsilon_l)=\sigma(\varepsilon)+\frac{2\beta p^\kappa}{1-p}\le\sigma(\varepsilon)\frac{3-p}{1-p},
\]
Lemma~\ref{lem:triangle} gives for all $(u,v)\in P$ and $\mu>0$
\begin{equation}
\label{eq:pair_exp}
\sum_{i=1}^{\infty}\varphi_i(\mu\tau_i(u,v))\le\Phi\left(\mu\sigma(\varepsilon)\frac{3-p}{1-p}\right).
\end{equation}
Passing in \eqref{eq:chain_incr} to the limit along $m_j$, we obtain with probability one
\begin{equation}
\label{eq:sup_incr}
\sup_{\rho(t,s)<\varepsilon}|X(t) - X(s)| \leq \liminf_{j\to\infty}\,2 \sum_{l=\kappa+1}^{m_j}\zeta_l + \max_{(u,v)\in P} |X(u) - X(v)|.
\end{equation}

\textit{Step 3.} Let $q_l>1$, $l\ge\kappa$, $\sum_{l=\kappa}^\infty \frac{1}{q_l} = 1$. By Fatou's lemma and H\"older's inequality (\cite[p. 220]{BuldyginKoz2000})
\begin{equation}
\label{eq:hold_incr}
I \leq \Big( \E \exp\Big\{ \lambda q_\kappa \max_{(u, v) \in P} |X(u) - X(v)| \Big\} \Big)^{\frac{1}{q_\kappa}} \prod_{l=\kappa+1}^\infty \left( \E \exp\left\{ 2\lambda q_l\zeta_l \right\} \right)^{\frac{1}{q_l}}.
\end{equation}
For $u\in V_{\varepsilon_l}$ we have $\rho(u,\alpha_{l-1}(u))\le\varepsilon_{l-1}$, and $\sigma(\varepsilon_{l-1})=\beta p^{l-1}$. Therefore, by \eqref{eq:incr_exp} and the inequality $e^{|x|}\le e^x+e^{-x}$,
\begin{equation}
\label{eq:zeta_exp}
\E \exp\left\{ 2 \lambda q_l \zeta_l \right\} \le 2N_\T(\varepsilon_l)\exp\left\{\Phi(2 q_l\lambda\beta p^{l-1})\right\}.
\end{equation}
Since the set $P$ is symmetric, the maximum of $|X(u)-X(v)|$ over $P$ coincides with the maximum of $X(u)-X(v)$, and $P$ contains at most $N_\T^2(\varepsilon_\kappa)$ ordered pairs. Hence by Lemma~\ref{lem:series} and \eqref{eq:pair_exp}
\begin{equation}
\label{eq:P_exp}
\E \exp\Big\{ \lambda q_\kappa \max_{(u, v) \in P} |X(u) - X(v)| \Big\} \leq N_\T^2(\varepsilon_\kappa)\exp\left\{\Phi\left(q_\kappa\lambda\sigma(\varepsilon)\frac{3-p}{1-p}\right)\right\}.
\end{equation}

\textit{Step 4.} Put $q_l = \frac{1}{(1-p)p^{l-\kappa}}$, $l \ge \kappa$. Then $\sum_{l=\kappa}^\infty \frac{1}{q_l} = 1$, $\sum_{l=\kappa+1}^\infty \frac{1}{q_l} = p$ and
\[
2\lambda q_l \beta p^{l-1} = \frac{2\lambda \beta p^\kappa}{p(1-p)}\le\frac{2\lambda\sigma(\varepsilon)}{p(1-p)},\quad l\ge\kappa+1.
\]
From \eqref{eq:hold_incr}--\eqref{eq:P_exp} we obtain
\begin{equation}
\label{eq:I_before_entropy}
\begin{aligned}
I &\leq 2^p\exp\left\{(1-p)\,\Phi\left( \frac{\lambda\sigma(\varepsilon)(3 - p)}{(1 - p)^2} \right)+p\,\Phi\left( \frac{2\lambda\sigma(\varepsilon)}{p(1 - p)} \right)\right\}\times\\
&\times\exp\left\{(1-p)H_\T(\varepsilon_\kappa)+\sum_{l=\kappa}^\infty (1-p)p^{l-\kappa}H_\T(\varepsilon_l)\right\}.
\end{aligned}
\end{equation}

\textit{Step 5.} The function $u\mapsto r(N_\T(\sigma^{(-1)}(u)))$ does not increase and the length of the interval $[\beta p^{l+1},\beta p^l]$ is $(1-p)\beta p^l$. Using the convexity of $r(e^x)$ we can write
\begin{equation*}
\begin{aligned}
r\left(\exp\left\{ \sum_{l=\kappa}^\infty (1-p)p^{l-\kappa}H_\T(\varepsilon_l) \right\}\right) &\le \sum_{l=\kappa}^\infty (1-p)p^{l-\kappa}r\left(N_\T(\sigma^{(-1)}(\beta p^l))\right) \\
&\leq \frac{1}{\beta p^\kappa} \int_0^{\beta p^\kappa} r\Big( N_\T(\sigma^{(-1)}(u)) \Big) du\\
&=I_\sigma(\beta p^{\kappa-1},p).
\end{aligned}
\end{equation*}
By the same monotonicity $r(N_\T(\varepsilon_\kappa))\le I_\sigma(\beta p^{\kappa-1},p)$. Therefore the last exponent in \eqref{eq:I_before_entropy} does not exceed $\big(r^{(-1)}(I_\sigma(\beta p^{\kappa-1},p))\big)^{2-p}$, and the assertion of the theorem follows.
\end{proof}

\begin{theorem}
\label{prob_sup_diff}
Let the conditions of Theorem~\ref{exp_sup_diff} be satisfied. Then for any $p \in (0, 1)$, $x>0$ and $\varepsilon > 0$ such that $\sigma(\varepsilon)<\beta$
\begin{equation*}
\begin{aligned}
\dP & \left\{ \sup_{t,s \in \T \colon \rho(t,s)<\varepsilon} \left|\sum_{i=1}^{\infty}\left[w_i(t)X_i(t) - w_i(s)X_i(s)\right] - \left[f(t)-f(s)\right]\right| > x \right\} \\
& \le 2^p \inf_{\lambda > 0}\exp\left\{(1-p)\,\Phi\left( \frac{\lambda\sigma(\varepsilon)(3 - p)}{(1 - p)^2} \right) + p\,\Phi\left( \frac{2\lambda\sigma(\varepsilon)}{p(1 - p)} \right)\right. \\
& \left.+ \lambda \left[ \delta(\varepsilon) - x \right] \right\}\\
& \times \Big(r^{(-1)}\big( I_\sigma(\beta p^{\kappa-1},p) \big)\Big)^{2-p},
\end{aligned}
\end{equation*}
where $\kappa$ is such a number that $\beta p^\kappa\le\sigma(\varepsilon)<\beta p^{\kappa-1}$.
\end{theorem}

\begin{proof}
The assertion follows from Theorem~\ref{exp_sup_diff} and Chebyshev's inequality $\dP\{\xi>x\}\le e^{-\lambda x}\E e^{\lambda\xi}$, $\lambda>0$.
\end{proof}

\section{Series of weighted fractional Brownian motions}
\label{sec:fbm}

In this section the results of Section~\ref{sec:incr} are applied to series of weighted fractional Brownian motions with a linear drift. For finite sums of such processes the corresponding bounds were obtained in \cite{Tykhonenko2026}.

\begin{theorem}
\label{gfbm_exp}
Let $B_i = (B_i(t), t \in [a,b])$, $i = \overline{1,\infty}$, $0 \le a < b < 1$ be independent strictly $\varphi_i$-sub-Gaussian fractional Brownian motion processes with determining constants $C_{\Delta_i}$, $C_\Delta=\sup_{i\ge1}C_{\Delta_i}<\infty$, and with Hurst indices $H_i$ from the set $\{H_{(l)}, l = \overline{1, L}\}$, $0 < H_{(1)} < \dots < H_{(L)} < \frac{1}{2}$. Let $c>0$ be a constant, $f(t)=ct$, $t\in[a,b]$, and let $w_i = \{w_i(t), t \in [a,b]\}$ be monotone increasing continuous weighting functions such that
$$
\big|w_i(t)-w_i(s)\big| \le g_i|t-s|^{H_i},\quad g_i\ge0.
$$
Denote $W_i = \sup_{t \in [a,b]} |w_i(t)|$, $D_i=C_\Delta\left(g_ib^{H_i} + W_i\right)$, and assume that there exist a continuous even function $\Phi$, monotone increasing on $[0,\infty)$, $\Phi(0)=0$, and a positive constant $D<\infty$ such that
\begin{equation}
\label{eq:D_cond}
\sum_{i=1}^{\infty}\varphi_i(\lambda D_i)\le\Phi(\lambda D),\quad \lambda>0.
\end{equation}
Then for all $x>0$ and $0<\varepsilon<\frac{b-a}{2}$ the following inequality holds true
\begin{equation}
\label{eq:fbm_bound}
\begin{aligned}
\dP & \left\{ \sup_{t,s \in [a,b] \colon |t-s|<\varepsilon} \left( \sum_{i=1}^{\infty} \big[w_i(t)B_i(t) - w_i(s)B_i(s)\big] - (ct - cs) \right) > x \right\} \\
& \le \inf_{p \in (0,1);\ \lambda > 0} 2^p\left(\frac{b-a}{\varepsilon}\left(\frac{e}{p}\right)^{1/H_{(1)}}\right)^{2-p} \exp\left\{ \lambda c\,\varepsilon - \lambda x \right. + \\
& + \left. (1-p)\,\Phi\left( \frac{\lambda D \varepsilon^{H_{(1)}}(3 - p)}{(1 - p)^2} \right)+p\,\Phi\left( \frac{2\lambda D\varepsilon^{H_{(1)}}}{p(1 - p)} \right) \right\}.
\end{aligned}
\end{equation}
In particular, if $\varphi_i\le\varphi$, $i\ge1$, where $\varphi$ is an N-function such that $\varphi(\sqrt{x})$, $x\ge0$, is convex, then one can put $\Phi=\varphi$ and $D=\left(\sum_{i=1}^{\infty}D_i^2\right)^{1/2}$, provided that this series converges.
\end{theorem}

\begin{proof}
Let us apply Theorem~\ref{prob_sup_diff} with $\T=[a,b]$ and the Euclidean metric $\rho(t,s) = |t-s|$. Taking into account the covariance structure of the process $B_i(t)$, we have for $s < t$
\begin{align*}
\tau_{\varphi_i}&(w_i(t)B_i(t) - w_i(s)B_i(s)) \le C_\Delta \left(\E\big(w_i(t)B_i(t)-w_i(s)B_i(s)\big)^2\right)^{1/2} \notag\\
&= C_\Delta\left(|w_i(t) - w_i(s)|(w_i(t)t^{2H_i} - w_i(s)s^{2H_i}) + w_i(t)w_i(s)|t-s|^{2H_i}\right)^{1/2} \notag\\
&= C_\Delta\left(|w_i(t) - w_i(s)| \times \right. \\
& \left. \times \left[w_i(t)(t^{2H_i} - s^{2H_i}) + s^{2H_i}(w_i(t) - w_i(s))\right] + w_i(t)w_i(s)|t-s|^{2H_i}\right)^{1/2} \notag\\
&\le C_\Delta\left(|w_i(t) - w_i(s)| \times \right. \\
& \left. \times \left[W_i(t^{2H_i} - s^{2H_i}) + b^{2H_i}|w_i(t) - w_i(s)|\right] + W_i^2|t-s|^{2H_i}\right)^{1/2} \notag\\
&\le C_\Delta\left(\left[b^{H_i}|w_i(t)-w_i(s)| + W_i|t-s|^{H_i}\right]^2\right)^{1/2} \le D_i|t-s|^{H_i},
\end{align*}
where we used that $t^{2H_i}-s^{2H_i}\le|t-s|^{2H_i}\le b^{H_i}|t-s|^{H_i}$ for $2H_i\le1$.

Put $\sigma_i(h) = D_ih^{H_i}$. Since $b-a<1$, we need only $0\le h\le1$, and for such $h$ we have $h^{H_i}\le h^{H_{(1)}}$. Hence by \eqref{eq:D_cond}
\[
\sum_{i=1}^{\infty}\varphi_i(\lambda\sigma_i(h))\le\sum_{i=1}^{\infty}\varphi_i(\lambda h^{H_{(1)}}D_i)\le\Phi(\lambda Dh^{H_{(1)}}),
\]
i.e. \eqref{eq:Phi_cond} holds with $\sigma(h)=Dh^{H_{(1)}}$. Condition \eqref{eq:Gamma_cond} also holds: $\gamma_i(u)=\tau_{\varphi_i}(B_i(u))\le C_\Delta u^{H_i}\le C_\Delta$, so that $|w_i(u)|\gamma_i(u)\le C_\Delta W_i\le D_i$ and $\Gamma(\lambda,u)\le\Phi(\lambda D)<\infty$. Thus Condition $W\Sigma$ is satisfied, $\sigma^{(-1)}(u)=(u/D)^{1/H_{(1)}}$, $\beta = D\left(\frac{b-a}{2}\right)^{H_{(1)}}$, and the condition $\varepsilon<\frac{b-a}{2}$ means that $\sigma(\varepsilon)<\beta$. Since $f(t)=ct$, Condition $F$ holds with $\delta(h)=ch$, and $\delta(\varepsilon)=c\,\varepsilon$.

As function $r(u)$ let us choose $r(u) = u^\alpha$, $u \geq 1$, $0 < \alpha < H_{(1)}$. Since $N_\T(u) \le \frac{b-a}{2u}+1$, for $0<u \le \beta$ the following estimate holds:
\begin{equation}
\label{eq:r_est}
r\left(N_\T\left(\sigma^{(-1)}(u)\right)\right) \le \left(\frac{b-a}{2(u/D)^{1/H_{(1)}}}+1\right)^\alpha \le \frac{(b-a)^\alpha}{(u/D)^{\alpha/H_{(1)}}}.
\end{equation}
Hence the entropy integral is finite, i.e. Condition $RW\Sigma$ is satisfied, and
\begin{equation}
\label{eq:r_inv_fbm}
\begin{aligned}
r^{(-1)}\left(I_\sigma(\beta p^{\kappa-1},p)\right) &\le \left(\frac{1}{\beta p^\kappa}\int_0^{\beta p^\kappa} \frac{(b-a)^\alpha D^{\alpha/H_{(1)}}}{u^{\alpha/H_{(1)}}}\,du\right)^{1/\alpha} \\
&= (b-a)\left(\frac{D}{\beta p^\kappa}\right)^{1/H_{(1)}}\left(1-\frac{\alpha}{H_{(1)}}\right)^{-1/\alpha}.
\end{aligned}
\end{equation}
The infimum of the right side of \eqref{eq:r_inv_fbm} is attained as $\alpha\to0$ and equals
\begin{equation}
\label{lim_r_inv_2}
(b-a)\left(\frac{eD}{\beta p^\kappa}\right)^{1/H_{(1)}}\le\frac{b-a}{\varepsilon}\left(\frac{e}{p}\right)^{1/H_{(1)}},
\end{equation}
where the last inequality follows from $\beta p^\kappa>p\sigma(\varepsilon)=pD\varepsilon^{H_{(1)}}$. Combining \eqref{lim_r_inv_2} with Theorem~\ref{prob_sup_diff} we obtain \eqref{eq:fbm_bound}. The last assertion of the theorem is proved in the same way as case 1) of Remark~\ref{rem:Phi}.
\end{proof}

\begin{theorem}
\label{gfbm_exp_2}
Let the conditions of Theorem~\ref{gfbm_exp} be satisfied, except that the Hurst indices $H_i$ belong to the set $\{H_{(l)}, l = \overline{1, L}\}$, $\frac{1}{2} < H_{(1)} < \dots < H_{(L)} < 1$, and
$$
D_i=C_\Delta \left(2H_ib^{2H_i-1}W_ig_i + b^{2H_i}g_i^2 + W_i^2\right)^\frac{1}{2}.
$$
Then for all $x>0$ and $0<\varepsilon<\frac{b-a}{2}$ inequality \eqref{eq:fbm_bound} holds true.
\end{theorem}

\begin{proof}
Taking into account the covariance structure of the process $B_i(t)$, we have for $s < t$
\begin{align*}
\tau_{\varphi_i}&(w_i(t)B_i(t) - w_i(s)B_i(s)) \le C_\Delta \left(\E\big(w_i(t)B_i(t)-w_i(s)B_i(s)\big)^2\right)^{1/2} \\
&= C_\Delta\left(|w_i(t) - w_i(s)| \times \right. \\
& \left. \times \left[w_i(t)(t^{2H_i} - s^{2H_i}) + s^{2H_i}(w_i(t) - w_i(s))\right] + w_i(t)w_i(s)|t-s|^{2H_i}\right)^{1/2} \\
&\le C_\Delta\left(|w_i(t) - w_i(s)| \times \right. \\
& \left. \times \left[2H_ib^{2H_i-1}W_i|t - s| + b^{2H_i}|w_i(t) - w_i(s)|\right] + W_i^2|t-s|^{2H_i}\right)^{1/2} \\
&\le C_\Delta\left(2H_ib^{2H_i-1}W_ig_i + b^{2H_i}g_i^2 + W_i^2\right)^{1/2}|t-s|^{H_i}=D_i|t-s|^{H_i},
\end{align*}
since $|t-s|^{1+H_i}\le|t-s|^{2H_i}$ for $|t-s|<1$. Again $C_\Delta W_i\le D_i$, so the rest of the proof repeats the proof of Theorem~\ref{gfbm_exp}.
\end{proof}

\begin{corollary}
\label{cor:gauss}
Let the conditions of Theorem~\ref{gfbm_exp} or Theorem~\ref{gfbm_exp_2} be satisfied with $\varphi_i(x)=x^2/2$, $i\ge1$, and $D=\left(\sum_{i=1}^{\infty}D_i^2\right)^{1/2}<\infty$. Then for all $0<\varepsilon<\frac{b-a}{2}$ and $x>c\,\varepsilon$
\begin{equation*}
\begin{aligned}
\dP & \left\{ \sup_{t,s \in [a,b] \colon |t-s|<\varepsilon} \left( \sum_{i=1}^{\infty} \big[w_i(t)B_i(t) - w_i(s)B_i(s)\big] - (ct - cs) \right) > x \right\} \\
& \le \inf_{p \in (0,1)} 2^p\left(\frac{b-a}{\varepsilon}\left(\frac{e}{p}\right)^{1/H_{(1)}}\right)^{2-p} \exp\left\{ -\frac{(x-c\,\varepsilon)^2}{2K(p)D^2\varepsilon^{2H_{(1)}}} \right\},
\end{aligned}
\end{equation*}
where $K(p)=\frac{(3-p)^2}{(1-p)^3}+\frac{4}{p(1-p)^2}$.
\end{corollary}

\begin{proof}
For $\Phi(x)=x^2/2$ the exponent in \eqref{eq:fbm_bound} equals $-\lambda(x-c\,\varepsilon)+\frac{\lambda^2}{2}K(p)D^2\varepsilon^{2H_{(1)}}$, and its minimum is attained at $\lambda=(x-c\,\varepsilon)/(K(p)D^2\varepsilon^{2H_{(1)}})$.
\end{proof}

\section{Conclusions}
\label{sec:concl}

In this paper the results on the distribution of the supremum of finite weighted sums of independent $\varphi$-sub-Gaussian processes with a continuous deviation were extended to infinite sums. For this purpose Condition $W\Sigma$ was formulated with a function $\Phi$ that bounds the sum $\sum_{i}\varphi_i(\lambda\sigma_i(h))$ for the whole sequence of the summands; for finite sums it reduces to the conditions used earlier, and in the case $\varphi_i\le\varphi$ with convex $\varphi(\sqrt{x})$ it reduces to the convergence of $\sum_i\sigma_i^2(h)$. Under this condition we proved the convergence of the series and estimated the distribution of its supremum with a deviation (Theorem~\ref{thm_3}) and of the supremum of its increments (Theorems~\ref{exp_sup_diff} and~\ref{prob_sup_diff}). For series of weighted fractional Brownian motions with a linear drift explicit bounds were obtained (Theorems~\ref{gfbm_exp} and~\ref{gfbm_exp_2}); in the Gaussian case the infimum over $\lambda$ is found in closed form (Corollary~\ref{cor:gauss}).

%\begin{funding}
%The research was conducted without financial support.
%\end{funding}

%\begin{conflictofinterest}
%The authors declare that they have no conflicts of interest.
%\end{conflictofinterest}

\end{document}